\documentclass[10pt]{article}
\ifdefined\pdfminorversion
\fi

\usepackage[margin=0.85in]{geometry}
\usepackage{amsmath,amssymb,booktabs,graphicx}
\usepackage[T1]{fontenc}
\usepackage{lmodern}
\usepackage{hyperref}
\newlength{\ztint}\newlength{\ztfrac}
\newcommand{\zt}[2]{%
  {\normalfont\ttfamily
   \settowidth{\ztint}{000000000000000000000000000000000000}%
   \settowidth{\ztfrac}{0000}%
   \makebox[\ztint][r]{#1}.\makebox[\ztfrac][l]{#2}}}
\hypersetup{
  colorlinks=true,linkcolor=black,urlcolor=blue,citecolor=black,
  pdftitle={Computed values of the Riemann zeta function on the critical line larger than the previously published maximum},
  pdfauthor={Anthony Stahura, Paul Stahura}
}

\title{\vspace{-0.6em}Computed values of the Riemann zeta function\\
on the critical line larger than the previously published maximum}
\author{Anthony Stahura\thanks{Independent researcher. Email address:
\href{mailto:anthony@stahura.net}{\texttt{anthony@stahura.net}}}
\and Paul Stahura\thanks{Independent researcher. Email address:
\href{mailto:paul+zeta@stahura.net}{\texttt{paul+zeta@stahura.net}}}}
\date{24 December 2026}

\begin{document}
\maketitle
\vspace{-1em}

\begin{abstract}
\noindent
The largest published value of Hardy's function
$|Z(t)|=|\zeta(\tfrac12+it)|$ known to us is due to
Tihanyi, Kov\'acs, and Kov\'acs~\cite{Tihanyi2017,TihanyiThesis}:
$|Z(t)|\approx 16874.202$ at
$t\approx 3.106788336290840\times 10^{32}$.
We report twenty-two larger sample values of $|Z(t)|$, each a grid maximum of
$|Z|$ in a short interval about a lattice candidate. The largest is
$|Z|\approx 28994.307$ at
$t\approx 2.039598903838916\times 10^{33}$.
Seven of the twenty-two occur at smaller $t$ than the published record.
Candidates come from Odlyzko / Bober--Hiary lattice reduction with first
coordinates on a $1/q$ grid ($q=32$) and with phases weighted by
$(p/2)^{-\gamma}$ ($\gamma=0.5$), together with small-integer
combinations and multiples of short vectors used to place centers in the
target height range. We rank them by truncated Euler products. A center
is kept only if $E_{10007}\ge 1.2\times 10^{4}$ and the product still
grows when more primes are included. We refine such a center by
maximizing $E_{10007}$ on a short fractional grid, and we order the
retained centers by the geometric mean of $E_{10007}$ and $E_{100003}$.
We then evaluate $Z$ on short intervals by Hiary's algorithm, with the
height carried in multiprecision. At lower height, without known
abscissae, the same lattice construction with centers ranked by
$E_{541}$ places a candidate within $0.5$ of $45$ of the $85$
successive maxima of $|Z|$ in $10^{12}\le t\lesssim 3.4\times 10^{17}$
in about $1.3$ hours on four GPUs.
\end{abstract}

\section{Setting}

At height $t\sim 10^{32}$, evaluating $Z(t)$ by the Riemann--Siegel formula
uses a main sum of length $N\sim(t/(2\pi))^{1/2}\sim 10^{15}$. Dense
sampling of $t$ is not feasible. The usual method is to choose sparse
candidate heights where many small primes satisfy $p^{it}\approx 1$,
and only then compute $Z$ in a short interval about each
guess~\cite{BoberHiary2016,Hiary2011}.

Table~\ref{tab:history} lists selected large values, including the largest
sample reported here.
Odlyzko computed $|Z|\approx 1581.7$ in 1989~\cite{Odlyzko1989}.
Bober and Hiary later reached the $10^{4}$ range using
Lenstra--Lenstra--Lov\'asz (LLL)~\cite{LLL} search together with Hiary's
$t^{1/3+o(1)}$ evaluator~\cite{BoberHiary2016,Hiary2011}.
Tihanyi, Kov\'acs, and Kov\'acs raised the published record by
Diophantine approximation search and high-precision
verification~\cite{Tihanyi2017,TihanyiThesis}.

\begin{table}[h]
\centering
\caption{Selected large values of $|Z(t)|$ (approximate $t$).}
\label{tab:history}
\small
\begin{tabular}{@{}llll@{}}
\toprule
Date & $|Z(t)|$ & $t$ (approx.) & Reference \\
\midrule
1989 & $1581.7$ & $5.033\times 10^{18}$ & Odlyzko~\cite{Odlyzko1989} \\
2018 & $16244.87$ & $3.925\times 10^{31}$ & Bober--Hiary~\cite{BoberHiary2016} \\
2017 & $16874.202$ & $3.107\times 10^{32}$ & Tihanyi--Kov\'acs--Kov\'acs~\cite{Tihanyi2017} \\
2026 & $28994.307$ & $2.040\times 10^{33}$ & Stahura--Stahura Table~\ref{tab:ours} \\
\bottomrule
\end{tabular}
\end{table}

The exact abscissa of the Tihanyi--Kov\'acs--Kov\'acs record is
$t=310678833629083965667540576593682.05$.

\section{How we search}

As in Odlyzko and Bober--Hiary, lattice reduction supplies sparse
candidates, truncated Euler products rank them, and $Z$ is evaluated only
nearby.

\subsection{Lattices and truncated Euler products}
\label{sec:lattice}

Write
\[
E_y(t)=\prod_{p\le y}\bigl|1-p^{-1/2-it}\bigr|^{-1}
\]
for the ordinary absolute Euler product through primes up to $y$ (no extra
weights on the factors). Each lattice is an Odlyzko-type simultaneous
approximation lattice on the logarithms of the first $m$ primes
$p_1,\ldots,p_m$~\cite{Odlyzko1989,BoberHiary2016}. Given a target height
$T$ at the top of the search range, a dimensionless scale factor $s$, a
height denominator $q$, and a weight exponent $\gamma$, set
\[
\Lambda=\mathrm{round}\bigl(s\,(q\,T)^{(m+1)/m}\bigr),\qquad
\beta_p=\mathrm{round}\Bigl(\frac{\Lambda\log p}{2\pi q}\Bigr),\qquad
a_p=\mathrm{round}\bigl(1024\,(p/2)^{-\gamma}\bigr),
\]
and let $D$ be the geometric mean of $a_{p_1},\ldots,a_{p_m}$, rounded to
an integer. We apply LLL~\cite{LLL}, as implemented in
fplll~\cite{fplll}, to the basis
\[
b_0=\bigl(D,\;a_{p_1}\beta_{p_1},\;\ldots,\;a_{p_m}\beta_{p_m}\bigr),\qquad
b_i=a_{p_i}\Lambda\,e_i\quad(1\le i\le m).
\]
The vector $k\,b_0+\sum_i n_i b_i$ has coordinates
$\bigl(kD,\;a_{p_i}(k\beta_{p_i}+n_i\Lambda)\bigr)$, so it is short when
every $k\beta_p$ is close to a multiple of $\Lambda$, that is, when
$(k/q)\log p/(2\pi)$ is close to an integer and hence $p^{ik/q}\approx 1$
for every $p\le p_m$. We use $\gamma=1/2$, so larger primes contribute
less to the lattice norm, and $q=32$. After reduction each row is divided
by its weights; its first coordinate $c_0=k$ is then an integer, and the
candidate height is $c_0/q$.

We do not use only the shortest reduced basis vectors. From a few of
the shortest basis vectors we also form small integer linear combinations
(coefficients in $\{-C,\ldots,C\}$, typically $C\le 3$), and integer
multiples of such vectors, so that a vector with $|c_0|/q$ below the
intended height range can still give a center inside that range.

We schedule $(m,s,C)$ online rather than from a fixed list, mixing
three kinds of move:
\begin{itemize}
\item \emph{Explore:} draw a fresh $(m,s,C)$, with $m$ chosen as below and
  log-spaced scale factors $s$. At lower height
  ($t\sim 10^{12}$--$10^{17}$) the same schedule uses smaller $m$,
  typically near $32$.
\item \emph{Exploit:} after a lattice yields a large $E_y$, reuse that
  successful parameter set (an ``elite'') with small changes in $m$, a
  multiplicative change in $s$, and a small change in the combination
  bound $C$, so later work concentrates near parameters that already
  produced large products.
\item \emph{Escape:} if a candidate falls in a Gram interval
  $[g_n,g_{n+1})$ already represented among retained centers, or if
  many successive lattices add no new high-$E_y$ height, jump farther in
  $m$ and $s$ instead of mild local mutation.
\end{itemize}
The choice of which $m$ to favor is a multi-armed bandit problem: the arms
are the discrete values of $m$, and we use UCB1 (upper confidence
bound)~\cite{UCB1}.
After each lattice the reward for that arm is large only when the lattice
yields a \emph{new} high-$E_y$ candidate. Duplicates and already-dominated
heights score near zero, so effort moves toward values of $m$ that have
produced large new products, while sparsely tried $m$ stay competitive.
Successful lattices are shared across machines. Coarse regions of
$(m,s,C)$ already examined are skipped, and near-duplicate heights at the
same Gram index are kept only once.

Search effort is shared across the height range of $t$. Over the
lattices whose candidates reached the evaluation queue at
$t>10^{31}$, $m$ ranged from $20$ to $96$ and $s$ from $0.11$ to about
$510$.

After a preliminary
screen by the Euler product over the first $25$ primes (retaining the
top quarter of candidates from each lattice), centers with large
$E_{10007}$ are refined by maximizing that product on a short fractional
grid ($\pm 0.2$ at step $0.01$) about the candidate height $c_0/q$. We then
extend the product through primes up to $10^{6}$, and further through
primes up to $10^{7}$ when $E_{10007}\ge 2.5\times 10^{4}$ or
$0.9\,E_{10007}\le E_{10^6}<E_{10007}$. A center passes the growth
test if the deepest product computed is at least $E_{10007}$. Only centers
with $E_{10007}\ge 1.2\times 10^{4}$ that pass the growth test are
eligible for automatic Riemann--Siegel evaluation. The ranking score of
such a center is the geometric mean
\[
\sqrt{E_{10007}(t)\,E_{100003}(t)}.
\]
The ordered list that decides which center is evaluated next is sorted
by this score. At these heights double precision gives no correct digits
of the phases $t\log p$ modulo $2\pi$, so we compute phases
by fixed-point modular arithmetic and form the magnitude product in
double precision, scoring many centers in parallel on GPUs.

\subsection{Riemann--Siegel evaluation}

For the highest-scoring centers we run a Riemann--Siegel
evaluation on a short interval about the refined center (typically of
half-width $\tfrac12$), sampled at spacing $\Delta t\approx 0.0011$, using
an implementation of Hiary's $t^{1/3+o(1)}$
method~\cite{BoberHiary2016,Hiary2011} with Taylor truncation order
$j=10$ in the quadratic exponential sums (the a priori truncation tables
in~\cite{BoberHiary2016} begin at higher order). The reported peak is the
maximum of $|Z|$ among those sample points. Interpolating the samples, the
continuous maximum exceeds the tabulated sample maximum by at most $0.44$
over all rows of Table~\ref{tab:ours} (the largest gap is for
$|Z|\approx 21769.822$).

Precisely, we report the discrete sample maximum of
\[
\widehat{Z}(t)=2\,\Re\!\bigl(e^{-i\theta(t)}\widetilde{\mathcal{M}}(t)\bigr),
\qquad
\widetilde{\mathcal{M}}(t)\approx\mathcal{M}(t)=\sum_{n\le N} n^{-1/2+it},
\]
where $\widetilde{\mathcal{M}}$ is the Riemann--Siegel main sum
$\mathcal{M}$ as computed by Hiary's method (height carried in
multiprecision; the sum itself in double precision). The classical
correction and remainder terms are omitted. After an exact main sum with
the usual corrections, Gabcke's bound gives a remainder below
$0.053\,t^{-5/4}<10^{-40}$ at $t\sim 10^{32}$~\cite{Gabcke1979}
(as quoted by~\cite{BoberHiary2016}); the omitted leading correction is of
size $\sim t^{-1/4}\approx 10^{-8}$, which is negligible next to
$|Z|\sim 10^{4}$. We do not have a rigorous a priori bound on
$|\widetilde{\mathcal{M}}-\mathcal{M}|$ at truncation order $j=10$ tight
enough for the printed digits.

A Gram point $g_n$ is defined by $\theta(g_n)=n\pi$, where $\theta$ is the
Riemann--Siegel theta function; consecutive Gram points $g_n$ and
$g_{n+1}$ bound a short interval of length about $2\pi/\log(t/2\pi)$.

\section{Results}

Table~\ref{tab:ours} lists twenty-two sample maxima larger than the published
record $\approx 16874.202$, ordered by decreasing $|Z(t)|$. The
published record is the last row. Each of our rows is the maximizing sample
on its evaluation grid as above. Digits of $|Z|$ are those of the computed
sample maximum (rounded). $t$ is that sample abscissa, rounded to four
decimals. On the $|Z|\approx 17413.810$ peak below, two separately configured
Hiary-type evaluations of the same grid disagree by at most
$4.67\times 10^{-4}$ in absolute value. We therefore print three
decimals of each $|Z|$. That cross-check was done only for that one peak.
The $|Z|\approx 17413.810$ interval was found by lattice reduction before
lattice parameters were recorded.

\begin{table}[!htbp]
\centering
\caption{Sample maxima larger than the published record (ordered by
decreasing $|Z(t)|$). Last row: published record
(Tihanyi--Kov\'acs--Kov\'acs). Columns $m$, $s$, and $T$ are the lattice
parameters of Section~\ref{sec:lattice}, with $\gamma=1/2$ and $q=32$ for the three
largest values and $\gamma=0$ and $q=1$ for the others;
dashes mark parameters that were not recorded or do not apply.}
\label{tab:ours}
\setlength{\tabcolsep}{3pt}
\begin{tabular}{@{}llrrrr@{}}
\toprule
$|Z(t)|$ & $t$ & $\log_{10}t$ & $m$ & $s$ & $T$ \\
\midrule
$28994.307$ &
  \zt{2039598903838915632848124150279189}{6772} & $33.310$ & $75$ & $5.52$ & $4\times 10^{33}$ \\
$27608.648$ &
  \zt{1749776624051426285087016612626644}{5703} & $33.243$ & $84$ & $5.89$ & $4\times 10^{33}$ \\
$26364.443$ &
  \zt{3604551704997294341003488564434169}{3605} & $33.557$ & $59$ & $5.52$ & $4\times 10^{33}$ \\
$26176.250$ &
  \zt{2968056316815183747631095234963351}{9557} & $33.472$ & $47$ & $2.92$ & $4\times 10^{33}$ \\
$25239.934$ &
  \zt{645266696326754595353755558253636}{9999} & $32.810$ & $40$ & $0.65$ & $4\times 10^{33}$ \\
$24746.506$ &
  \zt{553602798456997433382707945924475}{0312} & $32.743$ & $44$ & $1.43$ & $4\times 10^{33}$ \\
$23772.221$ &
  \zt{3637156049963108664689808831308872}{9891} & $33.561$ & $40$ & $2.91$ & $4\times 10^{33}$ \\
$23539.180$ &
  \zt{1201476947196421950516331008019691}{9688} & $33.080$ & $51$ & $3.38$ & $4\times 10^{33}$ \\
$23182.046$ &
  \zt{168561078954874952231349313414207}{9990} & $32.227$ & $47$ & $0.14$ & $4\times 10^{33}$ \\
$22985.947$ &
  \zt{675210451392310160603118898062226}{0323} & $32.829$ & $36$ & $6.65$ & $4\times 10^{33}$ \\
$22652.891$ &
  \zt{604987567081547267055688287899309}{0066} & $32.782$ & $44$ & $1.15$ & $4\times 10^{33}$ \\
$22185.096$ &
  \zt{507790201841507151478670118892467}{0345} & $32.706$ & $49$ & $2.06$ & $4\times 10^{33}$ \\
$21769.822$ &
  \zt{2070037372265802175221126758293577}{9944} & $33.316$ & $49$ & $2.12$ & $4\times 10^{33}$ \\
$21696.428$ &
  \zt{633639250948372633901567604736776}{0477} & $32.802$ & $41$ & $0.68$ & $4\times 10^{33}$ \\
$21076.516$ &
  \zt{531135933817106209824286637619013}{0046} & $32.725$ & $42$ & $0.49$ & $4\times 10^{33}$ \\
$20824.877$ &
  \zt{248599517725799162477970417656483}{0232} & $32.396$ & $47$ & $17.47$ & $3.2\times 10^{32}$ \\
$20640.789$ &
  \zt{650593600522587784436436182012242}{9856} & $32.813$ & $47$ & $1.36$ & $4\times 10^{33}$ \\
$20492.955$ &
  \zt{256693826110822156660636218338717}{9534} & $32.409$ & $46$ & $71.84$ & $3.2\times 10^{32}$ \\
$20003.777$ &
  \zt{87855934285455917708215602157498}{0089} & $31.944$ & $39$ & $67.43$ & $3.2\times 10^{32}$ \\
$19404.084$ &
  \zt{164322752631402078514528673740076}{9976} & $32.216$ & $44$ & $0.40$ & $4\times 10^{33}$ \\
$17990.266$ &
  \zt{103417801382762051204459810247658}{0079} & $32.015$ & $51$ & $0.11$ & $4\times 10^{33}$ \\
$17413.810$ &
  \zt{227252276716716690939396058862273}{9874} & $32.357$ & --- & --- & --- \\
\midrule
$16874.202$ &
  \zt{310678833629083965667540576593682}{05} & $32.492$ & --- & --- & --- \\
\bottomrule
\end{tabular}
\end{table}

\begin{figure}[!htbp]
\centering
\includegraphics[width=0.95\linewidth]{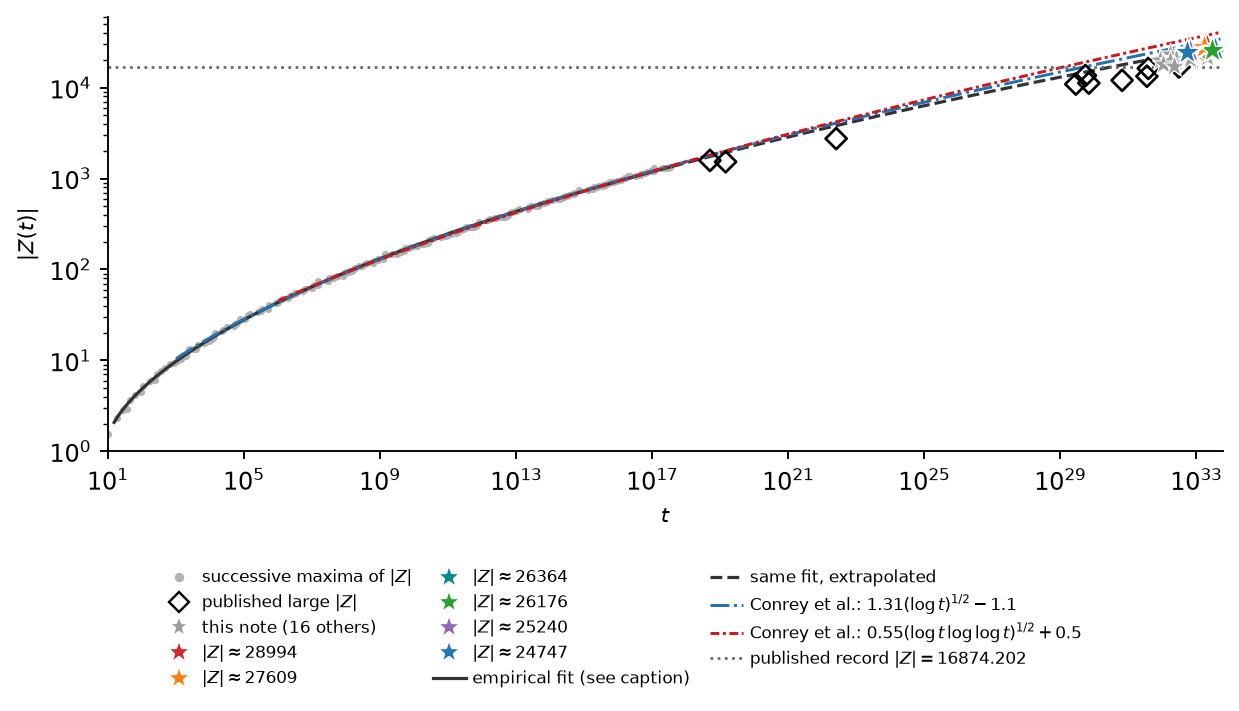}
\caption{A successive maximum (gray) is the first peak of $|Z|$ taller than
every earlier peak (here up to $t\lesssim 3.4\times 10^{17}$; data of
Conrey, Farmer, Hiary, Looi, Pearce-Crump, Rubinstein, Stahura, and
Stahura~\cite{ConreyEtAl2026}). Stars are the sample maxima of
Table~\ref{tab:ours}: the six largest $|Z|$ in the same colors as in
Figure~\ref{fig:peaks}, the rest in gray. The solid curve is the
least-squares fit
$\log|Z|=\alpha+(\beta+\delta/\log\log t)(\log t/\log\log t)^{1/2}$
($\log$ the natural logarithm) to the $233$ successive maxima with
$t>e^{e}$ ($\alpha\approx -3.132$, $\beta\approx 3.418$,
$\delta\approx -1.074$); the values of Table~\ref{tab:ours} are not used
in the fit. The dashed black curve continues that fit. The blue dash-dot curve is the
empirical description $\log|Z|\approx 1.31(\log t)^{1/2}-1.1$ of
Conrey et al.~\cite{ConreyEtAl2026}, drawn for $t>10^{3}$. The red
broken curve is their second empirical description
$\log|Z|\approx 0.55(\log t\,\log\log t)^{1/2}+0.5$, drawn for
$t>10^{6}$. Black diamonds are published large
values~\cite{Odlyzko1989,BoberHiary2016,BoberHiaryData,TihanyiThesis},
not used in the fit.}
\label{fig:overview}
\end{figure}

\begin{figure}[!htbp]
\centering
\includegraphics[width=0.95\linewidth]{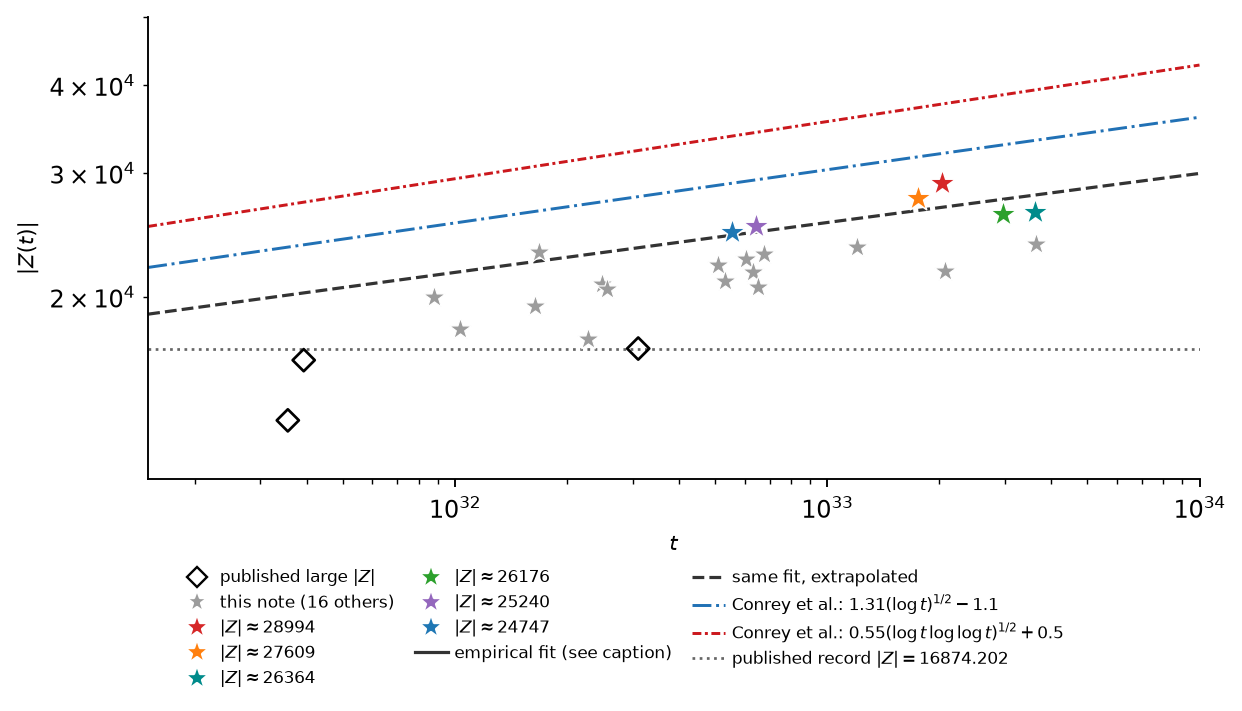}
\caption{Zoom of Figure~\ref{fig:overview} onto the height range of
Table~\ref{tab:ours}. Colored stars mark the six largest $|Z|$; gray
stars are the remaining samples. The dashed black curve is the same fit to
the successive maxima ($\alpha\approx -3.132$, $\beta\approx 3.418$,
$\delta\approx -1.074$). The blue and red curves are the two empirical
descriptions of Conrey et al.~\cite{ConreyEtAl2026} shown in
Figure~\ref{fig:overview}.}
\label{fig:overviewZoom}
\end{figure}

Figures~\ref{fig:overview} and~\ref{fig:overviewZoom} place the twenty-two sample
maxima against published large values of $|Z|$ and three empirical growth
curves.

\clearpage

\begin{figure}[!htbp]
\centering
\includegraphics[width=\linewidth]{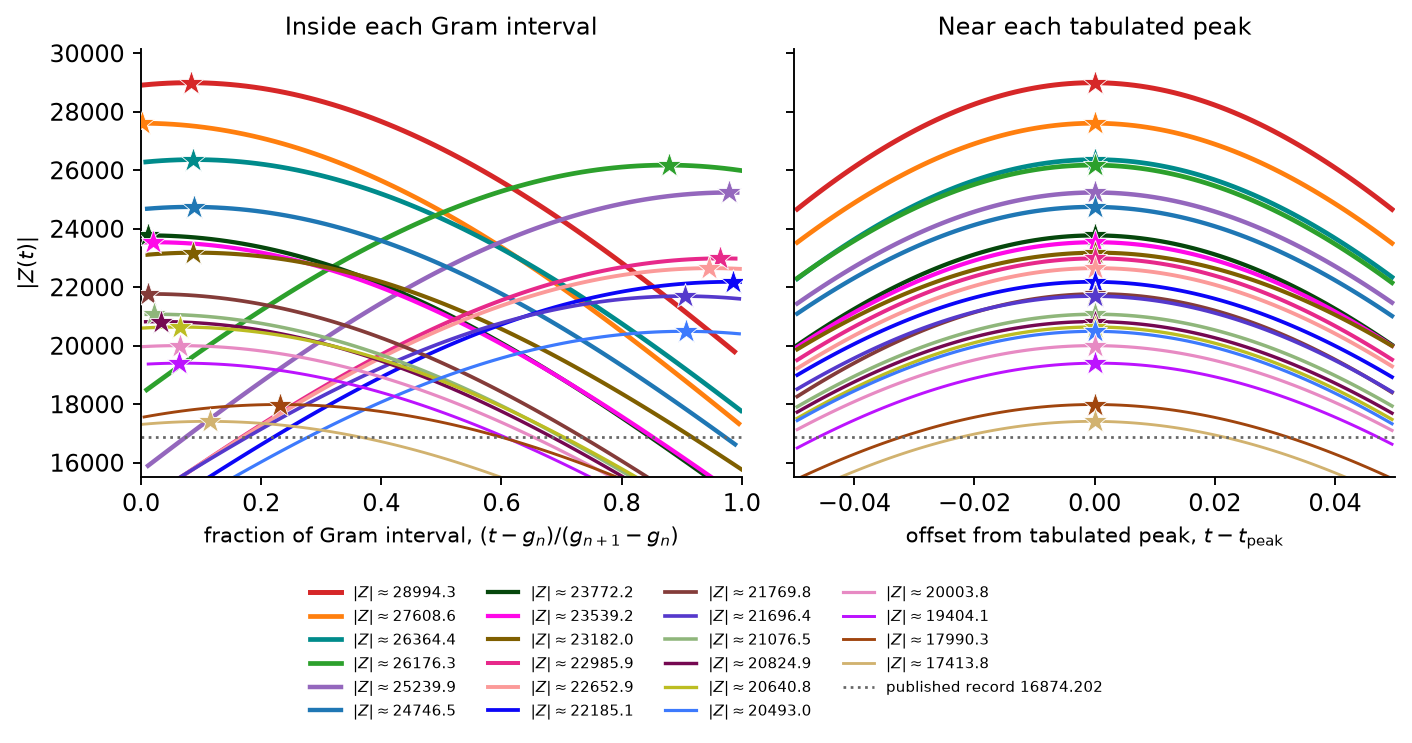}
\caption{Sampled $|Z(t)|$ near the twenty-two heights in Table~\ref{tab:ours}.
Left: position inside the Gram interval
($(t-g_n)/(g_{n+1}-g_n)$). Right: zoom about each tabulated peak
($t-t_{\mathrm{peak}}$). Stars mark the tabulated maxima. The dotted
line is the published record $16874.202$.}
\label{fig:peaks}
\end{figure}

Figure~\ref{fig:peaks} plots $|Z|$ at the sampled heights about the twenty-two
peaks of Table~\ref{tab:ours}. The left panel places each scan in its Gram
interval $[g_n,g_{n+1}]$, so the maxima sit at different fractions of that
interval. The right panel zooms about each tabulated sample maximum
(width $0.10$).

The tabulated heights $t$ are enough for re-evaluation with any Hiary-style
Riemann--Siegel implementation on a short interval about each $t$.

\clearpage

\section{Checks at lower height}

At $10^{12}\le t\lesssim 3.4\times 10^{17}$ a list of successive maxima of
$|Z|$, complete under the Riemann Hypothesis, is given by
Conrey et al.~\cite{ConreyEtAl2026}. There are $85$ such maxima in that
range. We ran the same lattice construction as above ($\gamma=1/2$,
$q=32$) on four GPUs, without using those abscissae as inputs. Here
centers are ranked by $E_{541}$ alone rather than by the geometric mean
$\sqrt{E_{10007}E_{100003}}$, and the admission threshold
$E_{10007}\ge 1.2\times 10^{4}$ is not applied: it is calibrated for
$t\sim 10^{32}$, and at the known maxima in this range $E_{10007}$ lies
between about $430$ and $2500$. This check therefore tests the lattice
construction and an $E_{541}$ ranking, not the full admission rule used
for Table~\ref{tab:ours}. A center matches a known maximum if it lies
within $0.5$ of it; at these heights that window spans about four to six
Gram intervals.

After about $1.3$ hours the search matched $45$ of the $85$ maxima
(about $39$ after $0.5$ hours and $42$ after $1$ hour). Continuing to
$4$ hours added no further matches. Of the $40$ unmatched maxima,
$28$ ($70\%$) lie in
$14\le\log_{10}t<17$ (miss rates $53\%$, $48\%$, $71\%$ in decades $14$,
$15$, $16$), and $5$ more lie in decade $17$ (miss rate $62\%$, $5$ of
$8$), versus $15\%$--$36\%$ in decades $12$--$13$.

At $t\sim 10^{32}$, Riemann--Siegel evaluation is costly, so a matched
center must also sit high in the $E_{541}$-ordered list. We measure that
position inside fixed two-decade buckets
$[10^{12},10^{14})$, $[10^{14},10^{16})$, and $[10^{16},10^{18})$.
In each bucket, centers are sorted by decreasing $E_{541}$; the rank of a
matched center is its place in that list (rank $1$ is best). These counts
are cumulative: a center of rank $3$ is counted in every column with
threshold $\ge 3$. Among the $45$ matched maxima at $1.3$ hours, the
median rank is $72$. Of all $85$ known maxima, the number whose matching
center has rank $\le K$ is
\begin{center}
\begin{tabular}{@{}lcccc@{}}
\toprule
$K$ & $5$ & $10$ & $50$ & $100$ \\
\midrule
rank $\le K$ & $5$ & $6$ & $18$ & $25$ \\
\bottomrule
\end{tabular}
\end{center}
The appendix lists every rediscovered
maximum with its rank and with $E_{541}$, $E_{10007}$ at the known
abscissa.

\appendix
\section{Rediscovered successive maxima}

\begingroup
\small
\setlength{\tabcolsep}{4pt}
\noindent
\begin{tabular}{@{}rrlrrr@{}}
\toprule
$i$ & $\log_{10}t^\star$ & $t^\star$ & rank & $E_{541}$ & $E_{10007}$ \\
\midrule
210 & $15.837$ & $6.869284\times10^{15}$ & $1$ & $2225$ & $1761$ \\
166 & $13.391$ & $2.458788\times10^{13}$ & $2$ & $1263$ & $769$ \\
200 & $15.388$ & $2.442419\times10^{15}$ & $2$ & $2070$ & $1089$ \\
229 & $17.293$ & $1.965229\times10^{17}$ & $2$ & $2758$ & $1669$ \\
174 & $13.818$ & $6.579137\times10^{13}$ & $3$ & $1226$ & $901$ \\
205 & $15.629$ & $4.257233\times10^{15}$ & $10$ & $1664$ & $1762$ \\
159 & $12.766$ & $5.831344\times10^{12}$ & $11$ & $1095$ & $475$ \\
196 & $15.274$ & $1.879367\times10^{15}$ & $11$ & $1595$ & $1046$ \\
160 & $12.810$ & $6.458553\times10^{12}$ & $15$ & $1076$ & $609$ \\
230 & $17.373$ & $2.362329\times10^{17}$ & $16$ & $2162$ & $2527$ \\
221 & $16.673$ & $4.715050\times10^{16}$ & $18$ & $1960$ & $1730$ \\
164 & $13.099$ & $1.256262\times10^{13}$ & $20$ & $1029$ & $552$ \\
185 & $14.492$ & $3.102498\times10^{14}$ & $22$ & $1480$ & $1534$ \\
227 & $17.057$ & $1.139522\times10^{17}$ & $25$ & $1934$ & $1849$ \\
201 & $15.451$ & $2.822895\times10^{15}$ & $31$ & $1503$ & $1237$ \\
207 & $15.656$ & $4.531395\times10^{15}$ & $38$ & $1387$ & $1582$ \\
194 & $15.212$ & $1.628273\times10^{15}$ & $45$ & $1366$ & $1281$ \\
216 & $16.278$ & $1.897936\times10^{16}$ & $47$ & $1787$ & $1671$ \\
167 & $13.432$ & $2.707020\times10^{13}$ & $53$ & $934$ & $654$ \\
189 & $14.704$ & $5.060445\times10^{14}$ & $54$ & $1340$ & $1465$ \\
162 & $12.996$ & $9.918400\times10^{12}$ & $60$ & $1014$ & $658$ \\
172 & $13.702$ & $5.036715\times10^{13}$ & $65$ & $1045$ & $848$ \\
212 & $15.976$ & $9.460455\times10^{15}$ & $72$ & $1278$ & $1368$ \\
197 & $15.279$ & $1.899830\times10^{15}$ & $74$ & $1279$ & $1010$ \\
175 & $13.917$ & $8.258265\times10^{13}$ & $98$ & $882$ & $851$ \\
161 & $12.873$ & $7.466630\times10^{12}$ & $106$ & $863$ & $510$ \\
195 & $15.234$ & $1.712699\times10^{15}$ & $123$ & $1190$ & $1124$ \\
179 & $14.289$ & $1.946920\times10^{14}$ & $138$ & $1176$ & $734$ \\
152 & $12.377$ & $2.381375\times10^{12}$ & $146$ & $821$ & $583$ \\
209 & $15.765$ & $5.820848\times10^{15}$ & $179$ & $1158$ & $2455$ \\
169 & $13.617$ & $4.141887\times10^{13}$ & $195$ & $828$ & $771$ \\
150 & $12.164$ & $1.459387\times10^{12}$ & $235$ & $769$ & $429$ \\
220 & $16.653$ & $4.497158\times10^{16}$ & $279$ & $1459$ & $1828$ \\
155 & $12.619$ & $4.154423\times10^{12}$ & $294$ & $812$ & $635$ \\
178 & $14.194$ & $1.562354\times10^{14}$ & $301$ & $1092$ & $1282$ \\
171 & $13.666$ & $4.636670\times10^{13}$ & $372$ & $732$ & $932$ \\
177 & $14.049$ & $1.118596\times10^{14}$ & $526$ & $1013$ & $935$ \\
151 & $12.247$ & $1.765497\times10^{12}$ & $559$ & $676$ & $590$ \\
170 & $13.654$ & $4.503859\times10^{13}$ & $625$ & $671$ & $878$ \\
180 & $14.342$ & $2.196420\times10^{14}$ & $664$ & $947$ & $731$ \\
215 & $16.216$ & $1.645160\times10^{16}$ & $792$ & $1221$ & $2204$ \\
153 & $12.413$ & $2.589877\times10^{12}$ & $1628$ & $608$ & $583$ \\
154 & $12.507$ & $3.210708\times10^{12}$ & $1708$ & $588$ & $753$ \\
156 & $12.679$ & $4.778933\times10^{12}$ & $2012$ & $570$ & $675$ \\
181 & $14.397$ & $2.492093\times10^{14}$ & $2137$ & $778$ & $1360$ \\
\bottomrule
\end{tabular}
\endgroup

\medskip
\noindent\textit{$i$ is the index of the maximum in the list of~\cite{ConreyEtAl2026}. Rank is the position of the matching center among the}
\textit{retained centers in its two-decade bucket, ordered by $E_{541}$}
\textit{(rank $1$ is best). $E_{541}$ and $E_{10007}$ are evaluated at the known abscissa $t^\star$.}


\begin{thebibliography}{99}
\bibitem{UCB1}
P.~Auer, N.~Cesa-Bianchi, and P.~Fischer,
\textit{Finite-time analysis of the multiarmed bandit problem},
Machine Learning \textbf{47} (2002), 235--256.
\bibitem{BoberHiary2016}
J.~W.~Bober and G.~A.~Hiary,
\textit{New computations of the Riemann zeta function on the critical line},
Exp.\ Math.\ \textbf{27} (2018), no.~2, 125--137; arXiv:1607.00709.
\bibitem{BoberHiaryData}
J.~W.~Bober and G.~A.~Hiary,
\textit{Computations of the Riemann zeta function},
data page, \url{https://people.maths.bris.ac.uk/~jb12407/data/zeta/},
accessed December 2026.
\bibitem{ConreyEtAl2026}
J.~B.~Conrey, D.~W.~Farmer, G.~A.~Hiary, S.~Looi, A.~Pearce-Crump,
M.~O.~Rubinstein, A.~Stahura, and P.~Stahura,
\textit{Champions of the Riemann zeta function},
arXiv:2612.39589, 2026.
\bibitem{fplll}
The FPLLL development team,
\textit{fplll, a lattice reduction library},
\url{https://github.com/fplll/fplll}.
\bibitem{Gabcke1979}
W.~Gabcke,
\textit{Neue Herleitung und explizite Restabsch\"atzung der Riemann--Siegel-Formel},
PhD thesis, Georg-August-Universit\"at G\"ottingen, 1979.
\bibitem{Hiary2011}
G.~A.~Hiary,
\textit{Fast methods to compute the Riemann zeta function},
Ann.\ of Math.\ (2) \textbf{174} (2011), 891--946.
\bibitem{LLL}
A.~K.~Lenstra, H.~W.~Lenstra, Jr., and L.~Lov\'asz,
\textit{Factoring polynomials with rational coefficients},
Math.\ Ann.\ \textbf{261} (1982), 515--534.
\bibitem{Odlyzko1989}
A.~M.~Odlyzko,
\textit{The $10^{20}$-th zero of the Riemann zeta function and 175 million of its neighbors},
unpublished manuscript, 1992 revision of a 1989 manuscript;
\url{https://www-users.cse.umn.edu/~odlyzko/unpublished/}.
\bibitem{Tihanyi2017}
N.~Tihanyi, A.~Kov\'acs, and J.~Kov\'acs,
\textit{Computing extremely large values of the Riemann zeta function},
J.\ Grid Computing \textbf{15} (2017), no.~4, 527--534.
\bibitem{TihanyiThesis}
N.~Tihanyi,
\textit{Numerical computing of extremely large values of the Riemann--Siegel $Z$-function},
PhD thesis, E\"otv\"os Lor\'and University, 2019.
\end{thebibliography}
\end{document}